\documentclass[12pt]{article}

\usepackage[utf8]{inputenc}
\usepackage[T1]{fontenc}
\usepackage[english]{babel}
\usepackage{geometry}
\usepackage{setspace}
\usepackage{amsmath, amssymb, amsthm}
\usepackage{booktabs}
\usepackage{array}
\usepackage{tikz}
\usetikzlibrary{arrows.meta, positioning}
\usepackage[hidelinks]{hyperref}

\newtheorem{definition}{Definition}
\newtheorem{theorem}{Theorem}

\title{\textbf{Possibility Measures, Fuzzy Logic, and Quantum Measurement:\\ From Zadeh's Possibility Theory and Orlov's Wave Logic to Non-Additive Quantum Probabilities}}

\author{Elmira A. Isayeva}
\date{Instutute of Physics, 
Ministry of science and Education of Azerbaijan Baku Az 1043, Javid av. 33, e-mail: eaisaeva@mail.ru}

\begin{document}

\maketitle

\begin{abstract}
We develop a mathematical and logical framework linking Zadeh's theory of fuzzy sets and possibility measures with the structure of quantum probability amplitudes and directional cosines in Hilbert space. Building upon an earlier preliminary study (Isayeva, 2024), we establish a formal correspondence between the modulus of a quantum state's directional cosine $\Pi_k = |\langle e_k | \psi \rangle| = \cos\alpha_k$ and Zadeh's possibility distribution, while the Born rule $P_k = |\langle e_k | \psi \rangle|^2 = \cos^2\alpha_k$ emerges as its quadratic shadow. We prove two general results: first, that Zadeh's necessity measure $N(A) = 1 - \sin\alpha$, the Born probability $P(A) = \cos^2\alpha$, and the possibility measure $\Pi(A) = \cos\alpha$ satisfy the strict ordering $N(A) \le P(A) \le \Pi(A)$ across $\alpha \in [0,\pi/2]$ with maximal epistemic gap at $\alpha = \pi/4$; and second, that in an $n$-dimensional Hilbert space, total quantum possibility satisfies the $\ell_1/\ell_2$ superadditivity bounds $1 \le \sum_{k=1}^n \Pi_k \le \sqrt{n}$. Finally, we connect these non-additive quantum structures to Yuri Orlov's wave logic of intention and Hume's epistemic distinction between actualized events (``is'') and dispositional potentialities (``ought'').
\end{abstract}


\vspace{1em}

\section{Introduction: Classical Probability, Quantum Logic, and Possibility}

A foundational tension in twentieth-century physics and mathematical logic lies in the structural divergence between Kolmogorov's additive probability theory (Kolmogorov, 1933) and the non-classical calculus of quantum amplitudes (Birkhoff \& von Neumann, 1936; Bell, 1964; Aspect et al., 1982). In classical statistical mechanics, probabilities reflect an observer's incomplete knowledge of pre-existing deterministic trajectories---the epistemic standpoint famously articulated by Laplace and Ostrogradsky. In quantum mechanics, by contrast, Heisenberg's uncertainty principle and Bell's theorem demonstrate that indeterminacy is intrinsic to the state description prior to measurement (Bohr, 1935; Einstein et al., 1935; Wigner, 1961).

In an earlier preliminary paper (Isayeva, 2024), it was suggested that standard Kolmogorov probability spaces are structurally too narrow to capture pre-measurement quantum potentiality, invoking Lotfi Zadeh's fuzzy sets and possibility theory (Zadeh, 1965, 1978) alongside Yuri Orlov's wave logic of consciousness (Orlov, 1982). The present article substantially extends and formalizes that initial sketch into a rigorous mathematical framework. Specifically:
\begin{enumerate}
    \item We formulate an explicit mapping between quantum directional cosines in complex Hilbert space and Zadeh's dual measures of possibility ($\Pi$) and necessity ($N$).
    \item We prove exact ordering inequalities connecting necessity, Born probability, and possibility in two-outcome quantum measurements, identifying the point of maximal epistemic indeterminacy.
    \item We generalize the possibility--probability correspondence to arbitrary $n$-dimensional quantum bases, establishing sharp $\ell_1/\ell_2$ superadditivity bounds.
    \item We situate these non-additive quantum structures within the logical tradition of quantum fuzzy logic (Pykacz, 2015; Dubois \& Prade, 1988) and Hume's epistemic distinction between actualized outcomes and dispositional potentiality.
\end{enumerate}

\section{Directional Cosines and Zadeh's Possibility Distribution}

Let $\mathcal{H}$ be a complex Hilbert space associated with a quantum system, and let $\{|e_k\rangle\}_{k=1}^n$ be an orthonormal eigenbasis of a non-degenerate observable $\hat{E}$ with eigenvalues $\{E_k\}_{k=1}^n$. Any normalized pure state $|\psi\rangle \in \mathcal{H}$ admits the spectral expansion
\begin{equation}\label{eq:state_expansion}
|\psi\rangle = \sum_{k=1}^{n} c_k |e_k\rangle, \qquad c_k = \langle e_k | \psi \rangle \in \mathbb{C}, \qquad \sum_{k=1}^{n} |c_k|^2 = 1.
\end{equation}
In geometric terms, the modulus of each expansion coefficient defines a directional cosine in Hilbert space:
\begin{equation}\label{eq:dir_cosine}
|\langle e_k | \psi \rangle| = \cos\alpha_k, \qquad \alpha_k \in \left[0, \frac{\pi}{2}\right],
\end{equation}
where $\alpha_k$ measures the Hilbert-space angle between the state vector $|\psi\rangle$ and the eigenstate $|e_k\rangle$. When $\alpha_k = 0$, the system resides deterministically in $|e_k\rangle$; when $\alpha_k = \pi/2$, the outcome $E_k$ is strictly excluded.

In Zadeh's possibility theory (Zadeh, 1978; Dubois \& Prade, 1988), a possibility distribution $\pi: \Omega \to [0,1]$ on a finite universe of discourse $\Omega = \{\omega_1, \dots, \omega_n\}$ is normalized by $\max_{k} \pi(\omega_k) = 1$ (or weakly normalized by $\sum_k \pi(\omega_k) \ge 1$) and induces a non-additive possibility measure $\Pi(A) = \max_{\omega_k \in A} \pi(\omega_k)$ alongside a dual necessity measure $N(A) = 1 - \Pi(\bar{A})$.

\begin{definition}[Quantum Possibility and Necessity Assignments]\label{def:q_poss}
For a binary quantum partition $\Omega = \{A, \bar{A}\}$ spanned by orthonormal states $\{|e_1\rangle, |e_2\rangle\}$ with $|\psi\rangle = \cos\alpha\,e^{i\gamma_1}|e_1\rangle + \sin\alpha\,e^{i\gamma_2}|e_2\rangle$ ($\alpha \in [0,\pi/2]$), we define:
\begin{align}
\Pi(A) &= |\langle e_1 | \psi \rangle| = \cos\alpha, & \Pi(\bar{A}) &= |\langle e_2 | \psi \rangle| = \sin\alpha, \label{eq:poss_def}\\
N(A) &= 1 - \Pi(\bar{A}) = 1 - \sin\alpha, & N(\bar{A}) &= 1 - \Pi(A) = 1 - \cos\alpha, \label{eq:nec_def}\\
P(A) &= |\langle e_1 | \psi \rangle|^2 = \cos^2\alpha, & P(\bar{A}) &= |\langle e_2 | \psi \rangle|^2 = \sin^2\alpha. \label{eq:born_def}
\end{align}
\end{definition}

Definition~\ref{def:q_poss} separates two levels of description that are frequently conflated in discussions of quantum indeterminacy: the linear amplitude modulus $\Pi(A) = \cos\alpha$ quantifies the \emph{dispositional possibility} of outcome $A$ prior to projective registration, whereas the quadratic Born weight $P(A) = \cos^2\alpha$ quantifies the \emph{relative frequency} of actualized outcomes in an ensemble of repeated measurements.

\section{Ordering Theorems and Superadditivity Bounds}

We now prove two fundamental mathematical properties governing the relationship between Zadeh's possibility/necessity measures and Born probabilities.

\begin{theorem}[Epistemic Ordering and Maximal Indeterminacy Gap]\label{thm:ordering}
For every binary quantum state parametrized by $\alpha \in [0, \pi/2]$, the necessity measure $N(A)$, Born probability $P(A)$, and possibility measure $\Pi(A)$ satisfy the strict chain of inequalities
\begin{equation}\label{eq:chain_ineq}
0 \le N(A) \le P(A) \le \Pi(A) \le 1,
\end{equation}
with equality $N(A) = P(A) = \Pi(A)$ holding if and only if $\alpha \in \{0, \pi/2\}$ (eigenstate certainty). Moreover, the total possibility excess $\Delta_{\Pi}(\alpha) = \Pi(A) + \Pi(\bar{A}) - 1$ and the epistemic gap $\Delta_{E}(\alpha) = \Pi(A) - N(A)$ both attain their unique global maximum at $\alpha = \pi/4$, where
\begin{equation}\label{eq:max_gap}
\Delta_{\Pi}\!\left(\frac{\pi}{4}\right) = \sqrt{2} - 1 \approx 0.4142, \qquad \Delta_{E}\!\left(\frac{\pi}{4}\right) = \sqrt{2} - 1 \approx 0.4142.
\end{equation}
\end{theorem}

\begin{proof}
For $\alpha \in [0, \pi/2]$, we have $0 \le \cos\alpha \le 1$ and $0 \le \sin\alpha \le 1$. Since $x^2 \le x$ for all $x \in [0,1]$, it follows immediately that $P(A) = \cos^2\alpha \le \cos\alpha = \Pi(A)$, with equality iff $\cos\alpha \in \{0,1\}$, i.e., $\alpha \in \{0, \pi/2\}$. To verify $N(A) \le P(A)$, observe that
\begin{equation}
P(A) - N(A) = \cos^2\alpha - (1 - \sin\alpha) = \sin\alpha - \sin^2\alpha = \sin\alpha(1 - \sin\alpha) \ge 0,
\end{equation}
which vanishes if and only if $\sin\alpha \in \{0,1\}$, again corresponding to $\alpha \in \{0, \pi/2\}$. Next, consider the possibility excess $\Delta_{\Pi}(\alpha) = \cos\alpha + \sin\alpha - 1 = \sqrt{2}\sin(\alpha + \pi/4) - 1$. On $[0,\pi/2]$, $\sin(\alpha + \pi/4)$ achieves its unique maximum of $1$ at $\alpha = \pi/4$, yielding $\Delta_{\Pi}(\pi/4) = \sqrt{2} - 1$. Similarly, $\Delta_{E}(\alpha) = \Pi(A) - N(A) = \cos\alpha + \sin\alpha - 1 = \Delta_{\Pi}(\alpha)$, completing the proof.
\end{proof}

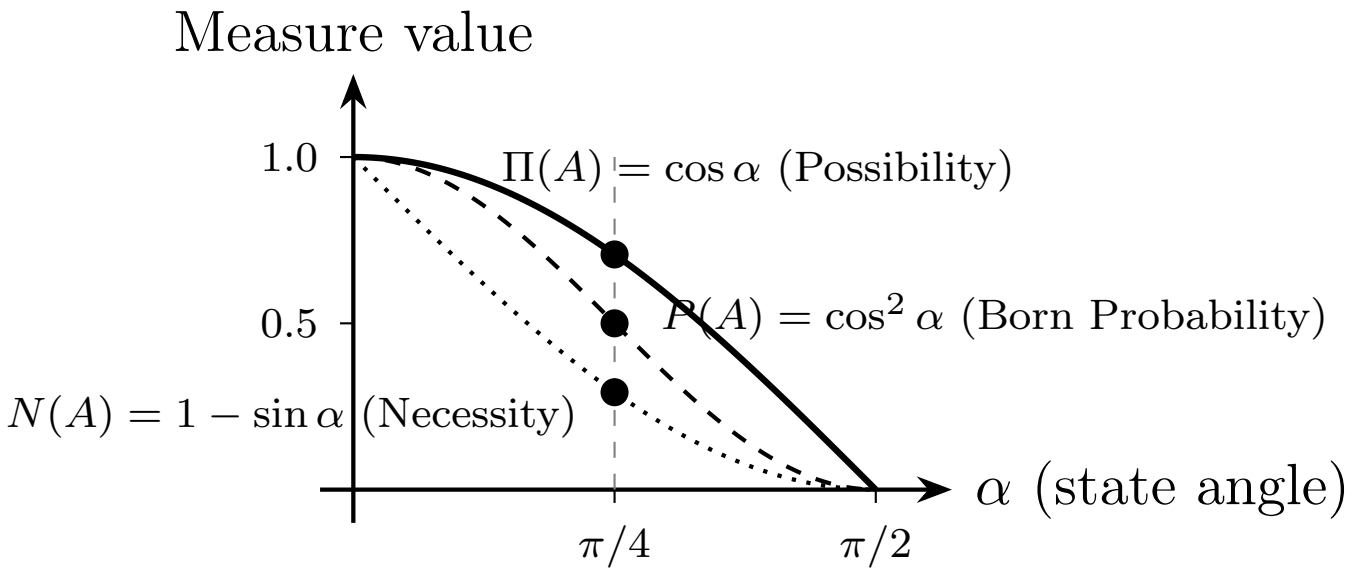
\begin{figure}[htbp]
\centering
\begin{tikzpicture}[scale=2.2, >=Stealth]
  \draw[->, thick] (-0.1,0) -- (1.8,0) node[right, font=\small] {$\alpha$ (state angle)};
  \draw[->, thick] (0,-0.1) -- (0,1.25) node[above, font=\small] {Measure value};
  \draw[thin] (0,0.5) -- (-0.04,0.5) node[left, font=\scriptsize] {$0.5$};
  \draw[thin] (0,1.0) -- (-0.04,1.0) node[left, font=\scriptsize] {$1.0$};
  \draw[thin] (0.7854,0) -- (0.7854,-0.04) node[below, font=\scriptsize] {$\pi/4$};
  \draw[thin] (1.5708,0) -- (1.5708,-0.04) node[below, font=\scriptsize] {$\pi/2$};
  \draw[dashed, gray] (0.7854,0) -- (0.7854,1.0);
  \draw[very thick, black, domain=0:1.5708, samples=80] plot (\x, {cos(\x r)});
\node[font=\scriptsize, right] at (0.38,0.96) {$\Pi(A) = \cos\alpha$ (Possibility)};
\draw[thick, black, dashed, domain=0:1.5708, samples=80] plot (\x, {(cos(\x r))^2});
\node[font=\scriptsize, right] at (0.86,0.52) {$P(A) = \cos^2\alpha$ (Born Probability)};
\draw[thick, black, dotted, domain=0:1.5708, samples=80] plot (\x, {1 - sin(\x r)});
\node[font=\scriptsize, left] at (0.74,0.22) {$N(A) = 1 - \sin\alpha$ (Necessity)};
\fill[black] (0.7854,0.7071) circle (1.2pt);
\fill[black] (0.7854,0.5) circle (1.2pt);
\fill[black] (0.7854,0.2929) circle (1.2pt);
\end{tikzpicture}
\caption{Comparison of Zadeh's possibility measure $\Pi(A) = \cos\alpha$ (solid), Born probability $P(A) = \cos^2\alpha$ (dashed), and Zadeh's necessity measure $N(A) = 1 - \sin\alpha$ (dotted) across $\alpha \in [0, \pi/2]$. At $\alpha = \pi/4$, the epistemic gap $\Pi(A) - N(A)$ reaches its maximum $\sqrt{2} - 1$.}
\label{fig:measures_comparison}
\end{figure}
Figure~\ref{fig:measures_comparison} illustrates how the Born probability $P(A)$ is sandwiched strictly between necessity $N(A)$ and possibility $\Pi(A)$ throughout the interior of the interval $(0, \pi/2)$. In particular, for the balanced superposition $\alpha = \pi/4$ (such as a Schr{"o}dinger cat state), $N(A) = 1 - \frac{\sqrt{2}}{2} \approx 0.293$, $P(A) = 0.500$, and $\Pi(A) = \frac{\sqrt{2}}{2} \approx 0.707$, capturing the intuition that both mutually exclusive outcomes remain strongly possible ($\Pi(A) + \Pi(\bar{A}) = \sqrt{2} > 1$) even though neither is necessary.
\begin{theorem}[$n$-Dimensional Superadditivity and $\ell_1/\ell_2$ Bounds]\label{thm:ndim}
Let $|\psi\rangle = \sum_{k=1}^n c_k |e_k\rangle$ be a normalized pure state in an $n$-dimensional Hilbert space ($n \ge 2$), and define the elementary possibility weights $\Pi_k = |c_k| = \cos\alpha_k$. Then the sum of elementary possibilities satisfies the sharp bounds
\begin{equation}\label{eq:l1_l2_bounds}
1 \le \sum_{k=1}^{n} \Pi_k \le \sqrt{n}.
\end{equation}
The lower bound $\sum_{k=1}^n \Pi_k = 1$ holds if and only if $|\psi\rangle$ coincides up to phase with a single basis eigenstate ($|c_j| = 1$ for some $j$), whereas the upper bound $\sum_{k=1}^n \Pi_k = \sqrt{n}$ holds if and only if $|\psi\rangle$ is a maximally uniform superposition ($|c_k| = 1/\sqrt{n}$ for all $k$).
\end{theorem}
\begin{proof}
By normalization of $|\psi\rangle$, the vector $\boldsymbol{\Pi} = (\Pi_1, \dots, \Pi_n) \in \mathbb{R}{\ge 0}^n$ lies on the non-negative orthant of the unit $\ell_2$-sphere: $|\boldsymbol{\Pi}|2 = \left(\sum{k=1}^n \Pi_k^2\right)^{1/2} = 1$. Since $0 \le \Pi_k \le 1$, we have $\Pi_k \ge \Pi_k^2$ for every $k$, and summing over $k$ yields
\begin{equation}
\sum{k=1}^{n} \Pi_k \ge \sum_{k=1}^{n} \Pi_k^2 = 1,
\end{equation}
with equality if and only if $\Pi_k(1 - \Pi_k) = 0$ for all $k$, i.e., exactly one $\Pi_j = 1$ and all others vanish. For the upper bound, applying the Cauchy--Schwarz inequality to $\boldsymbol{\Pi}$ and the all-ones vector $\mathbf{1} = (1,\dots,1)$ gives
\begin{equation}
\sum_{k=1}^{n} \Pi_k = \langle \boldsymbol{\Pi}, \mathbf{1} \rangle \le |\boldsymbol{\Pi}|_2 , |\mathbf{1}|_2 = 1 \cdot \sqrt{n} = \sqrt{n},
\end{equation}
with equality if and only if $\boldsymbol{\Pi}$ is proportional to $\mathbf{1}$, i.e., $\Pi_k = 1/\sqrt{n}$ for all $k$.
\end{proof}
\begin{figure}[htbp]
\centering
\begin{tikzpicture}[scale=1.05, >=Stealth]
\draw[->, thick] (-0.3,0) -- (4.5,0) node[right, font=\small] {$\Pi_1 = \cos\alpha$};
\draw[->, thick] (0,-0.3) -- (0,4.5) node[above, font=\small] {$\Pi_2 = \sin\alpha$};
\draw[very thick, black] (3.0,0) arc (0:90:3.0);
\node[black, font=\scriptsize, right] at (1.0,2.95) {$\ell_2$ sphere: $\Pi_1^2 + \Pi_2^2 = 1$};
\draw[thick, black, dashed] (0,3.0) -- (3.0,0);
\node[black, font=\scriptsize, below left] at (1.55,1.45) {$\ell_1$ simplex: $P_1 + P_2 = 1$};
\draw[thick, black, dotted] (0,4.24) -- (4.24,0);
\node[black, font=\scriptsize, right] at (3.15,1.25) {Maximal possibility: $\Pi_1 + \Pi_2 = \sqrt{2}$};
\fill[black] (2.12,2.12) circle (2.5pt);
\draw[->, gray] (0,0) -- (2.12,2.12);
\node[font=\scriptsize, right] at (2.22,2.15) {$\alpha = \pi/4$};
\end{tikzpicture}
\caption{Geometric relation between classical probability additivity ($P_1 + P_2 = 1$, dashed $\ell_1$ simplex), quantum amplitude normalization ($\Pi_1^2 + \Pi_2^2 = 1$, solid $\ell_2$ arc), and maximal quantum possibility ($\Pi_1 + \Pi_2 = \sqrt{2}$, dotted tangent).}
\label{fig:l1_l2_geometry}
\end{figure}
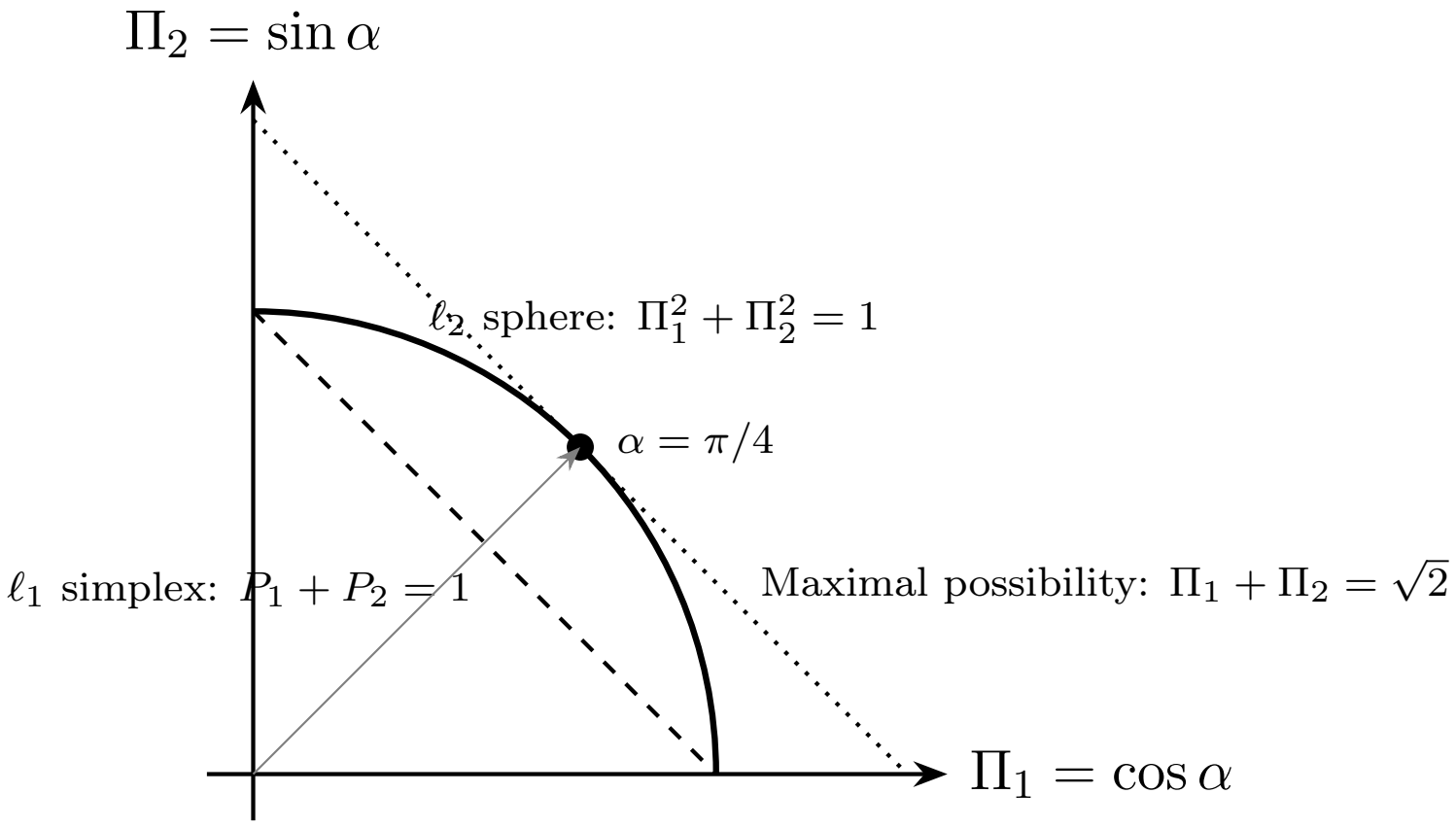
As illustrated in Fig.~\ref{fig:l1_l2_geometry}, classical Kolmogorov probabilities reside on the flat $\ell_1$ simplex ($\sum P_k = 1$), whereas quantum possibilities reside on the curved $\ell_2$ unit sphere ($\sum \Pi_k^2 = 1$), bulging outward into the superadditive region $1 < \sum \Pi_k \le \sqrt{n}$.
\section{Quantum Potential Wells, Orlov's Wave Logic, and Hume's Dichotomy}

To see how possibility distributions operate in concrete physical systems, consider a particle of mass $m$ confined in a one-dimensional infinite potential well $U(x) = 0$ for $x \in (0,L)$ and $U(x) = \infty$ otherwise. The stationary energy eigenstates are $\psi_n(x) = \sqrt{\frac{2}{L}}\sin\left(\frac{\pi n x}{L}\right)$ with eigenvalues $E_n = \frac{\pi^2 \hbar^2 n^2}{2mL^2}$ ($n = 1, 2, \dots$). For any state $|\psi\rangle = \sum_{n=1}^\infty c_n |\psi_n\rangle$, the spectral possibility weights $\Pi_n = |c_n|$ quantify the degree to which the system possesses the potentiality of exhibiting energy $E_n$ upon interaction with a measuring apparatus, even when the spatial wavefunction exhibits interference across non-commuting observables.

This structural distinction illuminates two longstanding conceptual problems in the foundations of quantum theory (summarized in Table~\ref{tab:synthesis}):

\begin{table}[htbp]
\centering
\caption{Synthesis of epistemic, logical, and mathematical levels in quantum measurement}
\label{tab:synthesis}
\small
\begin{tabular}{p{3.0cm} p{3.4cm} p{3.6cm} p{3.8cm}}
\toprule
\textbf{Level of Description} & \textbf{Mathematical Object} & \textbf{Additivity Law} & \textbf{Epistemic Meaning} \\
\midrule
\textbf{Quantum Potentiality} & State vector $|\psi\rangle = \sum c_k |e_k\rangle$ & Coherent linear superposition & Pre-measurement disposition (``ought'' / intention) \\
\addlinespace
\textbf{Possibility Measure (Zadeh)} & $\Pi_k = |\langle e_k|\psi\rangle| = \cos\alpha_k$ & Superadditive: $1 \le \sum \Pi_k \le \sqrt{n}$ & Degree of feasibility of outcome $E_k$ \\
\addlinespace
\textbf{Necessity Measure (Zadeh)} & $N(A) = 1 - \Pi(\bar{A})$ & Subadditive: $N(A) \le P(A)$ & Guaranteed certainty of outcome $A$ \\
\addlinespace
\textbf{Classical Record (Born)} & $P_k = |\langle e_k|\psi\rangle|^2 = \cos^2\alpha_k$ & Additive: $\sum P_k = 1$ & Actualized statistical frequency (``is'') \\
\bottomrule
\end{tabular}
\end{table}

\begin{enumerate}
    \item \textbf{Yuri Orlov's Wave Logic of Intention:} In his seminal work on wave logic, Yuri Orlov (Orlov, 1982) modeled cognitive and physical indeterminacy through the rotation of a unit state vector in a complex plane, interpreting the directional angle $\alpha$ as the system's ``intention'' or truth-value superposition prior to binary collapse. Within our framework, Orlov's angular intention corresponds directly to the Hilbert-space angle $\alpha_k$, while the projection $\cos\alpha_k$ supplies its rigorous possibility-theoretic valuation in Zadeh's sense.
    \item \textbf{Hume's ``Is--Ought'' Dichotomy and Actualization:} David Hume famously observed that normative or modal statements concerning what \emph{ought} to occur cannot be deduced solely from empirical catalogues of what \emph{is} (Hume, 1739). In the geometry of complex state space, the real axis of registered records corresponds to actualized historical events (``is''), governed by additive frequencies $P_k = \cos^2\alpha_k$, whereas the non-collinear state ray $|\psi\rangle$ embodies the system's dispositional potentiality (``ought'' / feasibility), governed by non-additive possibility weights $\Pi_k = \cos\alpha_k$. Measurement acts as the non-linear squaring projection $\Pi_k \mapsto \Pi_k^2 = P_k$ that collapses superadditive possibility into additive statistical reality.
\end{enumerate}

\section{Conclusion}

By formalizing the correspondence between Hilbert-space directional cosines and Zadeh's possibility and necessity measures, we have shown that the Born rule $P_k = \cos^2\alpha_k$ naturally embeds within a broader non-additive possibility calculus. Our two main theorems establish that necessity, Born probability, and possibility obey the universal ordering $N(A) \le P(A) \le \Pi(A)$ with maximal epistemic gap $\sqrt{2} - 1$ at $\alpha = \pi/4$, and that $n$-dimensional quantum possibilities satisfy the $\ell_1/\ell_2$ superadditivity bounds $1 \le \sum_{k=1}^n \Pi_k \le \sqrt{n}$. Extending an earlier exploratory sketch (Isayeva, 2024), these results bridge Zadeh's fuzzy logic, Orlov's wave logic, and quantum measurement theory without conflating pre-measurement potentiality with classical ignorance.

\section*{Acknowledgments}

Artificial intelligence language tools were used solely for English language polishing and LaTeX formatting assistance; all mathematical derivations, proofs, and conceptual formulations are entirely the author's own work.

\section*{Funding}

This research received no specific grant from any funding agency in the public, commercial, or not-for-profit sectors.

\section*{Competing Interests}

The author declares no competing interests.

\section*{Data Availability}

Data sharing is not applicable to this article as no new datasets were generated or analyzed during the current study.

\end{document}